\documentclass[12pt]{article}
\usepackage[margin=1in]{geometry}
\usepackage[T1]{fontenc}
\usepackage{lmodern}
\usepackage{microtype}
\usepackage{setspace}

\usepackage{amsmath, amssymb, amsthm}
\usepackage{mathtools}
\usepackage{bm}
\usepackage{makecell}

\usepackage{graphicx}
\graphicspath{{media/}}
\usepackage{booktabs}
\usepackage{xcolor}
\usepackage[shortlabels]{enumitem}
\usepackage{algorithm}
\usepackage{algpseudocode}

\usepackage[numbers,sort&compress]{natbib}
\usepackage[hidelinks]{hyperref}
\usepackage{cleveref}

\algnewcommand{\Input}{\item[\textbf{Input:}]}
\algnewcommand{\Output}{\item[\textbf{Output:}]}
\algnewcommand{\Initialization}{\item[\textbf{Initialization:}]}

\newcommand{\iid}{\overset{\mathrm{iid}}{\sim}}

\newcommand{\vmu}{\boldsymbol{\mu}}
\newcommand{\vepsilon}{\boldsymbol{\epsilon}}
\newcommand{\G}{\mathcal{G}}

\newcommand{\A}{\boldsymbol{A}}
\newcommand{\Q}{\boldsymbol{Q}}
\newcommand{\C}{\boldsymbol{C}}

\newcommand{\x}{\boldsymbol{x}}
\newcommand{\y}{\boldsymbol{y}}
\newcommand{\Y}{\mathbf{Y}}

\newcommand{\R}{\mathbb{R}}

\newcommand{\Z}{\mathcal{Z}}

\newcommand{\bH}{\mathbf{H}}

\newcommand{\z}{\boldsymbol{z}}
\newcommand{\vu}{\boldsymbol{u}}
\newcommand{\N}{\mathcal{N}}
\newcommand{\M}{\mathcal{M}}

\newcommand{\method}[1]{\textsf{#1}}

\newif\ifcomments
\commentstrue
\ifcomments
  \newcommand{\note}[1]{\textcolor{blue}{(Note: #1)}}
  \newcommand{\weiting}[1]{\textcolor{orange}{(Weiting: #1)}}
  \newcommand{\todo}[1]{\textcolor{red}{#1}}
\else
  \newcommand{\note}[1]{}
  \newcommand{\weiting}[1]{}
  \newcommand{\todo}[1]{}
\fi

\theoremstyle{definition}

\theoremstyle{remark}

\title{Inference-Oriented Model Reduction for Nonlinear Bayesian Smoothing Problems}

\author{
  Weiting Yi$^{1}$ \qquad Elizabeth Qian$^{1,2}$ \\[4pt]
  \small $^{1}$School of Computational Science and Engineering \\
  \small $^{2}$School of Aerospace Engineering \\
  \small Georgia Institute of Technology, Atlanta, GA, USA \\
  \small \texttt{\{wyi36, eqian\}@gatech.edu}
}

\date{\today}

\begin{document}
\maketitle

\begin{abstract}
We consider the Bayesian smoothing problem of inferring the initial condition of a nonlinear dynamical system from noisy measurements collected after the initial time.
Sampling-based inference tools such as MCMC for this problem require repeated forward simulations for different initial conditions, making inference intractable for high-dimensional dynamical systems due to the compounding challenges of the high number of samples required to characterize the high-dimensional posterior (the curse of dimensionality) and the expense of the high-dimensional forward simulation.
Likelihood-informed subspace (LIS) dimension reduction approaches mitigate the curse of dimensionality by inferring a reduced representation of the unknown parameter in a low-dimensional subspace spanned by directions that are most informed (relative to their prior uncertainty) by the data.
However, dimension reduction approaches alone still require evaluations of the expensive high-dimensional forward model for parameter samples taken from the low-dimensional LIS.
To further reduce costs and enable inference for large-scale nonlinear dynamical systems, we propose an \textit{inference-oriented} projection-based model reduction approach that uses the LIS to obtain a low-dimensional dynamical system that enables cheap approximation of the high-dimensional forward model. Numerical experiments on a Burgers' equation smoothing problem demonstrate that our proposed approach reduces posterior sampling wall time by an order of magnitude relative to dimension reduction alone, with order-of-magnitude lower error than state-of-the-art POD-based reduced models.
\end{abstract}

\clearpage
\section{Introduction}
Data assimilation describes the procedure of using data to update computational physics models by estimating unknown states in a dynamical system, with broad applications in ocean and atmospheric sciences and geophysical engineering \cite{asch2016data, evensen2022data} and beyond. 
Some specific applications include: global ocean circulation reanalysis \cite{wunsch2007practical, moore2019synthesis} , numerical weather prediction \cite{bauer2015quiet, houtekamer2016review}, and history-matching of petroleum reservoir models \cite{aanonsen2009ensemble, oliver2011recent}. 
In the Bayesian approach to data assimilation, the unknown state is endowed with a prior probability distribution, which is then updated to a posterior probability distribution by conditioning on the observed data \cite{reich2015probabilistic, law2015data}. 
For nonlinear systems, the posterior is not available in closed form, and must be approximated using sampling methods, such as Markov Chain Monte Carlo (MCMC) \cite{hastings1970monte, gelfand1990sampling}, and sequential Monte Carlo (SMC) \cite{neal2001annealed, del2006sequential}. 
Two compounding challenges pose barriers to widespread adoption of Bayesian data assimilation approaches for high-dimensional nonlinear systems: first, exploring a high-dimensional posterior requires many samples due to the curse of dimensionality; and second, each sample requires evaluation of an expensive forward model which simulates the high-dimensional dynamical system. 
Sampling-based Bayesian inference methods may thus become prohibitively expensive for high-dimensional nonlinear systems.

Dimension reduction approaches for Bayesian inverse problems seek to mitigate the curse of dimensionality by approximating the posterior only within a low-dimensional subspace.
These approaches are effective when the intrinsic dimension of the inverse problem is low, e.g., due to sparsity of measurements or smoothing properties of the forward operator~\cite{stuartInverseProblemsBayesian2010}.
Dimension reduction approaches for Bayesian inverse problems include methods based on truncation of the {K}arhunen--{L}o{\`e}ve expansion of the prior covariance~\cite{li2006efficient, li2015note, marzouk2009dimensionality}; methods based on eigendecompositions of the Hessian of the log-likelihood~\cite{lieberman2013hessian}; as well as active subspace methods~\cite{constantine2016accelerating, lam2020multifidelity}. 
In this work, we build on the \textit{likelihood-informed subspace} (LIS) approach introduced in~\cite{cui2014likelihood} for nonlinear inverse problems. 
The LIS generalizes an earlier work~\cite{spantini2015optimal}, which shows that the prior-to-posterior update in linear Gaussian Bayesian inverse problems can be optimally approximated in the span of the leading generalized eigenvector directions of the Hessian of the log-likelihood and the prior precision.
For nonlinear inverse problems, the Hessian depends on the unknown parameter, so \cite{cui2014likelihood} defines the global LIS to be the span of the generalized eigenvectors of the expected Hessian with respect to some reference distribution and the prior precision.
Further methodological development of LIS has included data-independent~\cite{cui2021data} as well as gradient-free~\cite{baptista2025Dimension} variants, and several works derive theoretical error bounds for the posterior approximation~\cite{zahm2022certified,baptista2022gradient,cui2022Unified}. 
By approximating the posterior distribution only within the LIS, computational speedups may be obtained for various posterior sampling methods, including MCMC~ \cite{cui2014likelihood, cui2016Dimensionindependent, cui2024multilevel}, Stein variational inference~\cite{chen2019projected, chen2020Projectedb}, and more~\cite{le2022low,beskos2018multilevel,brennan2020greedy,cui2014likelihood}.
LIS methods have seen success on a range of application problems, including in remote sensing~\cite{cui2014likelihood,
lamminpaa2019likelihood}, tomography~\cite{cui2021data}, and structural engineering~\cite{ehre2023certified, scheffels2026Likelihoodinformeda}.
Related ideas have been developed for goal-oriented inference~\cite{lieberman2013goal} and data-driven reduced modeling~\cite{otto2023model}.

The aforementioned dimension reduction approaches obtain speedups because fewer samples are required to characterize a low-dimensional posterior approximation than are needed for the high-dimensional full posterior. Furthermore, MCMC sampling approaches may exhibit improved mixing in lower-dimensional subspaces~\cite{cui2014likelihood}.
However, computing each sample of the low-dimensional posterior approximation still requires evaluation of the original expensive high-dimensional forward model, limiting the achievable speedups. 
To further reduce costs, computationally efficient surrogate models may be used to approximate the forward model.
Our focus is on \textit{projection-based model reduction}, which describes a class of methods that obtain computationally cheap approximations to high-dimensional systems by projecting the model governing equations onto a low-dimensional subspace~\cite{benner2015survey, kramer2026reduced}.
There are two primary classes of projection-based model reduction methods: snapshot-based and system-theoretic methods.
Snapshot-based methods, which include POD~\cite{sirovich1989low, berkooz1993proper} and reduced-basis methods~\cite{noor1980reduced, rozza2007reduced}, define the basis to accurately reconstruct a set of state snapshot data, e.g., taken at different times or parameter values.
System-theoretic methods, which include balancing \cite{moore1981principal, mullis1976synthesis} and interpolatory methods \cite{beattie2009interpolatory, antoulas2020interpolatory}, define the basis to accurately approximate system-theoretic objects that describe the input-output map of a control system, such as the Hankel operator or the transfer function. 

Both snapshot-based and system-theoretic methods have been used to accelerate the solution of Bayesian inverse problems and data assimilation~\cite{peherstorfer2018survey,chen2017reduced,ghattas2021learning,frangos2010surrogate}. For example, snapshot-based methods have been used to accelerate MCMC~\cite{galbally2010nonlinear, cui2015data, cui2016scalable, manzoni2016accurate, lieberman2010parameter}, filtering methods~\cite{pagani2017efficient, silva2025adaptive,albarakati2024projected, capellari2015damage, cerou2025adaptive}, as well as variational inference~\cite{aretz20193d}. System-theoretic methods are often combined with Kalman filters for data assimilation with dynamical systems  \cite{farrell2001state, ahuja2010feedback}.
However, classical snapshot-based and system-theoretic model reduction methods do not explicitly exploit the low-dimensional structure of the inference task that is exploited in dimension reduction approaches for Bayesian inference.
Several works that we describe as \textit{inference-oriented} model reduction methods seek to fill this gap: the works~\cite{qian2022model,konig2025Dimensiona, konig2023time, konig2026posterior, stavrinidesEnsembleKalmanApproach2025} establish connections between classical system-theoretic balanced truncation and the LIS for Bayesian smoothing problems for \textit{linear} dynamical systems, enabling efficient LIS-based model reduction with error \cite{konig2026posterior} and stability guarantees~\cite{qian2022model, konig2023time, konig2025Dimensiona}.
LIS-based model reduction methods and analysis have also been proposed for linear static systems~\cite{scheffels2026Likelihoodinformeda,lieErrorBoundsApproximate2026}.
For nonlinear systems, the work~\cite{freitag2024inference} extends the linear LIS-balanced truncation formulation of~\cite{qian2022model} to quadratic systems using ideas from system-theoretic balancing for quadratic systems, but reports limited stability radii for the resulting reduced models and does not demonstrate successful computational acceleration of the solution of Bayesian inverse problems.
The work~\cite{cui2016scalable} proposes a combination of LIS and POD in which the state snapshot data used to define the basis are taken from the posterior distribution restricted to the LIS, and demonstrates acceleration of MCMC sampling for the solution of parameter inference problems for static systems.
However, we emphasize again that the LIS-POD approach of~\cite{cui2016scalable} targets optimal (in the Euclidean norm) reconstruction of the available state snapshot data. As such, POD-based approaches may be sub-optimal in metrics used to measure distances between posterior distributions, because these are not the target of POD.

In this work, we present a new inference-oriented model reduction approach for Bayesian smoothing problems for nonlinear dynamical systems. 
Our method is based on Petrov-Galerkin projection onto the LIS associated with the Bayesian smoothing problem of inferring the initial condition of the system. We contrast our method with the LIS-POD approach of~\cite{cui2016scalable}, which uses Galerkin projection onto a POD basis defined using snapshots taken from the LIS. Additionally, in contrast to the approach in~\cite{freitag2024inference}, which proposes a nonlinear model reduction approach based on nonlinear system-theoretic ideas, our proposed approach is based on ideas from dimension reduction for nonlinear Bayesian inverse problems.
In the work~\cite{cui2014likelihood}, the LIS is built adaptively using MCMC samples from the posterior, where the MCMC samples require evaluation of the full model. We propose a new ROM-accelerated strategy, in which the adaptive LIS construction uses samples from the new inference-oriented reduced model.
We demonstrate our proposed model reduction framework, combined with Hamiltonian Monte Carlo (HMC), a gradient-based MCMC method, on a nonlinear Bayesian smoothing problem based on the viscous Burgers' equation.
Our numerical results show that our proposed approach leads to $\mathcal{O}(1\%)$ posterior errors with $\mathcal{O}(10)$ reduction in model size, corresponding to an $\mathcal{O}(10)\times$ speedup on this model problem. In contrast, existing POD-based model reduction approaches fail to accurately approximate the posterior, and LIS dimension reduction alone achieves limited speedups.

The remainder of this paper is organized as follows. 
\Cref{sec:background} introduces the nonlinear Bayesian smoothing problem formulation and relevant background.
\Cref{sec:method} introduces the proposed inference-oriented model reduction method. 
\Cref{sec:numerics} describes our numerical experiments. \Cref{sec:cls} concludes and discusses future research directions.  

\section{Background}
\label{sec:background}
In this section, we present the nonlinear Bayesian smoothing problem formulation in \Cref{sec:problem_setup} and summarize the likelihood-informed dimension reduction approach of \cite{cui2014likelihood}  in \Cref{sec:lis-dr}.

\subsection{Problem Setup}
\label{sec:problem_setup}

Let $\vu(t) \in \R^d$ denote the state of a dynamical system at time $t\in [0,T]$ which evolves according to a system of ODEs,  
\begin{align}
    \frac{\mathrm{d}\vu}{\mathrm{d}t} &= \A \vu + f(\vu), \quad \vu(0)= \x. 
    \label{eq:dynamics}
\end{align}
where $\A \in \R^{d\times d}$ is a linear operator (matrix), $f : \R^d \to \R^d$ is a general nonlinear operator, and $\x\in \R^d$ is the unknown initial state. For example, the system~\eqref{eq:dynamics} may result from spatial semi-discretization of a time-dependent PDE on $d$ grid points. 
We seek to infer $\x$ from indirect linear observations of the system states collected at times $0<t_1,t_2,\ldots,t_n$. That is, denote by $\mathcal{M}_i$ the nonlinear state flow map from $t=0$ to $t=t_i$ corresponding to the dynamics in~\eqref{eq:dynamics}. Then, the $i$th measurement $\y_i\in\R^{d_{\rm out}}$ is given by 
\begin{subequations} \label{eq:discrete-system}
    \begin{align}
        \y_i &= \C \vu(t_i) + \vepsilon_i = \C\mathcal{M}_i(\x)+\vepsilon_i, \quad \vepsilon_i \iid  \N (0, \Gamma_{\vepsilon})
        \label{eq:discrete-obs}
    \end{align}
\end{subequations}
where $\C \in \R^{d_\text{out}\times d}$ is linear observation operator.
An overall measurement model in the canonical form can be obtained by concatenating all $n$ observations and the corresponding noise and measurement operators. That is, let
\begin{align*}
    \mathbf{Y} = \begin{pmatrix} \y_1 \\ \y_2 \\ \vdots \\ \y_n \end{pmatrix}, 
    \quad 
    \vepsilon 
    = \begin{pmatrix}
    \vepsilon_1 \\ \vepsilon_2 \\ \vdots \\ \vepsilon_n
    \end{pmatrix}, 
    \quad 
    \G(\x) = \begin{pmatrix} \C\mathcal{M}_1(\x) \\ \C\mathcal{M}_2(\x) \\ \vdots \\ \C\mathcal{M}_n(\x) \end{pmatrix}, 
\end{align*}
so that 
\begin{align}
    \label{eq:gnr_ivp}
    \mathbf{Y} = \G(\x) + \vepsilon,
\end{align}
where $\mathbf{Y}\in\R^{d_\text{obs}}$ where $d_\text{obs} = n d_\text{out}$. Note that $\vepsilon \sim \mathcal{N}(\mathbf{0}, \Gamma_\text{obs})$ with $\Gamma_\text{obs} = I_n \otimes \Gamma_{\vepsilon}$.

The noise model and the forward operator together define the likelihood function  
\begin{align}
\label{eq:likelihood}
    L(\mathbf{Y} \mid \x) \propto \exp(-\eta(\x ;\mathbf{Y})),
\end{align}
where log-likelihood $\eta(\cdot ; \Y) : \R^d \to \R$ induced by Gaussian noise is the squared \emph{data misfit} , weighted by the observation noise covariance,
\begin{align}
    \label{eq:misfit}
    \eta(\x ; \mathbf{Y})
    = \frac{1}{2} \big\| \Gamma_\text{obs}^{-1/2} \big( \mathbf{Y} - \G(\x) \big) \big\|_2^2. 
\end{align}
We place a Gaussian prior on the initial state $\x$, i.e. 
$\pi_\text{pr}(\x) = \mathcal{N}(\x;\, \mu_\text{pr}, \Gamma_\text{pr})$, with mean
$\mu_\text{pr} \in \R^d$ and symmetric positive definite covariance
$\Gamma_\text{pr} \in \R^{d \times d}$, i.e.,
\begin{equation} \label{eq:prior}
    \pi_\text{pr}(\x) \propto \exp\!\left( -\frac{1}{2}
    \big\| \Gamma_\text{pr}^{-1/2} (\x - \mu_\text{pr}) \big\|_2^2 \right).
\end{equation}
The Bayesian posterior, also called the smoothing distribution, is then given by Bayes' rule:
\begin{align}
\label{eq:posterior}
   \pi(\x \mid \y_1, \dots, \y_n) = \pi_\text{post}(\x \mid \mathbf{Y}) \propto \pi_\text{pr}(\x) L(\mathbf{Y} \mid \x).
\end{align}  
Note that this Bayesian inverse problem formulation is a probabilistic formulation of the canonical strong-constraint 4D-Var data assimilation problem that reconstructs the system initial states through nonlinear least square.  Under the same perfect model assumption, the conditional distribution of any past state given all observations $\pi(\vu_i \mid \mathbf{Y})$ is a pushforward distribution of the $\pi(\x \mid \mathbf{Y})$ through a deterministic flow map $\mathcal{M}_i$, i.e. $\pi(\vu_i \mid \mathbf{Y})\coloneq {\M_i}_\sharp \pi(\x \mid \mathbf{Y})$. 

For the nonlinear dynamics~\eqref{eq:dynamics}, the state flow maps $\mathcal{M}_i$ is nonlinear and thus the forward operator $\G$ are nonlinear, so the posterior~\eqref{eq:posterior} is non-Gaussian and generally has no closed form.
Markov Chain Monte Carlo (MCMC) methods are the gold standard for Bayesian inference in this setting because they are asymptotically exact compared to other variational methods that are restricted to specific classes of approximate posteriors.
However, MCMC performance suffers in our setting due to two principal challenges: (i) inefficient mixing of the Markov chain in high dimensions, leading to many forward operator evaluations being needed to obtain independent samples, and (ii) the high expense of each forward operator evaluation which requires simulating the high-dimensional system.

\subsection{Likelihood-Informed Dimension Reduction}
\label{sec:lis-dr}

In this section, we summarize the likelihood-informed dimension reduction approach for nonlinear Bayesian inverse problems from \cite{cui2014likelihood, cui2016scalable}, which exploits the intrinsic low-dimensional prior-to-posterior update structure arising in many practical data assimilation settings~\cite{stuartInverseProblemsBayesian2010}. 
The central idea is to identify directions of the parameter space $\R^d$ that are both uncertain under the prior and informative of the data. 
Let $\nabla_{\x} \G(\x) \in \R^{d_\text{obs}\times d}$ denote the Jacobian of $\G$ evaluated at $\x$. Then, the Hessian of the log-likelihood~\eqref{eq:misfit} may be approximated by a Gauss-Newton-type approximation of the form:
\begin{align}
    \label{eq: gn_hessian}
      H(\x) \coloneqq \nabla_{\x} \G(\x)^\top \Gamma_\text{obs}^{-1} \nabla_{\x} \G(\x) \in\R^{d\times d}.
\end{align}
Note that $\x^\top H(\x) \x=\|\Gamma_{\rm obs}^{-1/2}\nabla_{\x} \G(\x)\,\x\|^2$, so that $H(x)$ can be interpreted as measuring the local sensitivity of the observations $\y$ to the parameters $\x$. 
To obtain a global measure of sensitivity, the work~\cite{cui2014likelihood} averages $H(\x)$ over the posterior,
\begin{align}
\label{eq:global_hess}
    \bH = \int_{\R^d} H(\x)\, \pi_\text{post}(\x \mid \mathbf{Y})\, \mathrm{d}\x.
    \end{align}
We refer to $H(\x)$ as the \emph{local Hessian} and to $ \bH\in \R^{d\times d}$ as the \emph{global Hessian}.
Because the expectation of $H(\x)$ with respect to the posterior cannot be computed exactly, ~\cite{cui2014likelihood} approximates~\eqref{eq:global_hess} from samples using an adaptive algorithm. Further details are given in \Cref{sec:global_lis_basis}.

The likelihood informed subspace (LIS) can be defined via a generalized eigenvalue problem. That is, let $\Phi\in\R^{d\times d}$ satisfy 
\begin{align}
    \bH \Phi = \Gamma_\text{pr}^{-1} \Phi \Lambda 
    \label{eq:gev}
\end{align}
where $\Phi=[\phi_1,\phi_2,\ldots,\phi_d]$ and $\Lambda = \textsf{diag}(\lambda_1,\lambda_2,\ldots,\lambda_d)$ contain eigenvector-eigenvalue pairs of the pencil $(\bH,\Gamma_{\rm pr}^{-1})$, ordered so that the eigenvalues are non-increasing.
An $r$-dimensional LIS is then defined to be $\textsf{Ran}(\Phi_r)$, where $\Phi_r$ denotes the submatrix containing the first $r$ eigenvectors in $\Phi$.
The basis vectors in $\Phi_r$ successively maximize the Rayleigh quotient $\frac{\phi^\top \bH \phi}{\phi^\top \Gamma_\text{pr}^{-1} \phi}$, subject to $\Gamma_\text{pr}^{-1}$-orthogonality to the preceding vectors.  As a result, the LIS can be interpreted as comprising directions of parameter space where the likelihood has the most impact on $\x$ relative to the prior.  

We now describe the construction of the LIS posterior approximation.
Note that the eigenvectors $\Phi$ simultaneously diagonalize $\bH$ and $\Gamma_{\rm pr}^{-1}$. Without loss of generality, we normalize $\Phi$ in the $\Gamma_{\rm pr}^{-1}$-norm, i.e., so that $\Phi^\top \Gamma_{\rm pr}^{-1}\Phi=I_d$.
Let $\Psi = \Gamma_{\rm pr}^{-1}\Phi$, and define $\Psi_r\in\R^{d\times r}$ to be the submatrix of $\Psi$ containing its first $r$ columns. Then, $P_r=\Phi_r\Psi_r^\top\in\R^{d\times d}$ is an oblique projector onto $\text{Ran}(\Phi_r)$.
Let $\Phi_\perp,\Psi_\perp\in\R^{d\times (d-r)}$ denote the submatrix containing the trailing $d-r$ columns of $\Phi, \Psi$. We can decompose the unknown parameter $\x$ as follows:
\begin{align}
    \label{eq:decomposition}
    \x = P_r \x + (I-P_r) \x = \Phi_r \x_r + \Phi_\perp \x_\perp
\end{align}
where $\x_r = \Psi_r^\top \x \in \R^r$ and $\x_\perp = \Psi_\perp^\top \x \in \R^{d-r}$.
The LIS posterior approximation retains the prior in the $\x_\perp$ coordinates associated with the complement of the LIS, and updates the $\x_r$ coordinates associated with the LIS based on the data, as follows
\begin{align}
\label{eq: posterior_lis_nonlinear}
    \widetilde{\pi}_\text{post}(\x \mid \mathbf{Y}) \propto \pi_\text{pr}(\x_\perp)\, \widetilde{\pi}_\text{post}(\x_r \mid \mathbf{Y}),
\end{align}
where $\pi_\text{pr}(\x_\perp)$ is the marginal prior  on $\x_\perp$, and $\widetilde{\pi}_\text{post}(\x_r \mid \mathbf{Y})$ is an $r$-dimensional posterior satisfying
\begin{align}
\label{eq:reduced_posterior}
     \widetilde{\pi}_\text{post}(\x_r \mid \mathbf{Y}) \propto \pi_\text{pr}(\x_r)\, L(\mathbf{Y} \mid \Phi_r \x_r).
\end{align}
The approximate posterior in \cref{eq: posterior_lis_nonlinear} enables efficient nonlinear Bayesian inversion in two ways: MCMC only needs to target the $r$-dimensional posterior $\widetilde{\pi}_\text{post}(\x_r \mid \mathbf{Y})$, and estimation for the posterior quantities (e.g. mean, variance) can be Rao--Blackwellized by exploiting the analytical form of $\pi_\text{pr}(\x_\perp)$. However, each evaluation of the projected likelihood in \cref{eq:reduced_posterior} still requires computing $\G(\Phi_r \x_r)$, i.e., simulating the $d$-dimensional system, which is still a computational bottleneck for large $d$ and long assimilation windows.

\section{Inference-Oriented Model Reduction}
\label{sec:method}
In this section, we introduce the inference-oriented model reduction method in \Cref{sec:io-pg-mor}, describe the adaptive LIS basis construction procedure from \cite{cui2014likelihood} together with our ROM-based acceleration in \Cref{sec:global_lis_basis}, and discuss the connections with existing model reduction methods in \Cref{sec:method_mor_compare}.

\subsection{Petrov-Galerkin Model Reduction with Likelihood-Informed Bases}
\label{sec:io-pg-mor}

We propose to combine the LIS \textit{dimension reduction} approach described in \Cref{sec:lis-dr} with an LIS-based \textit{model reduction} approach. 
The key difference is that dimension reduction approaches alone still require evaluation of the expensive full forward operator $\G$, which our model reduction approach will replace with an approximate forward operator $\widehat\G_r:\R^r\to \R^d$ that can be cheaply evaluated.

Our approximate forward operator $\widehat\G_r$ will be defined by a projection-based \textit{inference-oriented} reduced order model (IO-ROM) that projects the original system~\eqref{eq:dynamics} onto the LIS using a Petrov-Galerkin projection. 
That is, we approximate the state $\vu(t)$ in the span of the trial basis  $\Phi_r$ as 
\begin{align}
\label{eq:rom-rep}
    \vu(t) \approx \Phi_r \widehat{\vu}(t),
    \quad \text{with }
    \widehat{\vu}(t) \in \R^r,
\end{align}
where $\widehat{\vu}(t)$ contains the $r$-dimensional coordinates of $\vu(t)$ in the trial subspace and is referred to as the \emph{reduced state}.
The IO-ROM is then derived by substituting \cref{eq:rom-rep} into \cref{eq:dynamics} and enforcing the Petrov--Galerkin orthogonality condition
\begin{align}
\label{eq:petrov-galerkin}
\Psi_r^\top
\left(
\frac{\mathrm{d}}{\mathrm{d}t}\big(\Phi_r \widehat{\vu}(t)\big)
-
A \Phi_r \widehat{\vu}(t)
-
f\big(\Phi_r \widehat{\vu}(t)\big)
\right)
= 0,
\quad
\Psi_r \in \R^{d\times r},
\end{align}
Rearranging \cref{eq:petrov-galerkin} and recalling the normalization $\Phi_r^\top\Psi_r = I_r$ yields the ROM
\begin{align}
\label{eq: rom-general}
\frac{\mathrm{d}\widehat{\vu}(t)}{\mathrm{d}t}
=
\widehat{\A}\widehat{\vu}(t)
+
\Psi_r^\top f\big(\Phi_r \widehat{\vu}(t)\big),
\end{align}
with reduced operators $\widehat{\A}:\R^r \rightarrow \R^r$ and $\Psi_r^\top f(\Phi_r\cdot):\R^r \rightarrow \R^r.$ 
The resulting ROM preserves the state directions in $\text{ran}(\Phi_r)$ that are most informed by the likelihood and thus most important for inference, while having its residuals in $\text{ker}(\Psi_r^\top) =\text{ran}(\Phi_\perp)$, so the least likelihood-informed state directions are discarded. 

The reduced dynamical system~\eqref{eq: rom-general} defines our approximate forward operator $\widehat{\G}_r$ as follows:
\begin{align}
\label{eq:fwd_op_smoothing_rom}
\widehat{\G}_r(\x_r) = \begin{pmatrix} \C\Phi_r \widehat{\mathcal{M}}_1(\x_r) \\ \C\Phi_r \widehat{\mathcal{M}}_2(\x_r) \\ \vdots \\ \C\Phi_r \widehat{\mathcal{M}}_n(\x_r) \end{pmatrix}
\end{align}
where $\x_r$ is the reduced initial state, $\widehat{\mathcal{M}}_{i} : \R^r \to \R^r$ is the discrete flow map of the ROM \cref{eq: rom-general} from $t_0 = 0$ to $t_i$, and  $\C \Phi_r \in \R^{d_\text{out} \times r}$ maps the reduced state back to observations through the trial basis.
Our overall approximate posterior is then given by
\begin{align}
\label{eq:approx_red_post}
    \widehat{\pi}_\text{post}(\x_r \mid \Y) \propto \pi_\text{pr}(\x_r)\, \widehat{L}_r(\Y \mid \x_r),
\end{align}
with the approximate projected likelihood and the corresponding data misfit function as, 
\begin{align}
\label{eq:io_rom_misfit}
\widehat{L}_r(\mathbf{Y} \mid \x_r) \propto \exp\big(-\widehat{\eta}_r(\x_r; \Y)\big), \quad 
    \widehat{\eta}_r(\x_r; \Y)
    = \frac{1}{2} \big\| \Gamma_\text{obs}^{-1/2} \big(\Y - \widehat{\G}_r(\x_r)\big) \big\|_2^2.
\end{align}
Comparing~\eqref{eq:approx_red_post} with~\eqref{eq:reduced_posterior} shows the difference between LIS model reduction and LIS dimension reduction: our model reduction approach additionally approximates the likelihood using an approximate forward model $\widehat{G}_r$.

Evaluating the approximate forward model $\widehat{G}_r$ requires simulating the $r$-dimensional reduced dynamics~\eqref{eq: rom-general}.
When the nonlinear operator admits a quadratic form as $f(\vu(t)) = \Q (\vu(t)\otimes\vu(t) )$ with $\Q\in \R^{d\times d^2}$ and the Kronecker product $\vu(t)\otimes\vu(t)$, both $\widehat{\A}$ and $\widehat{\Q}$ can be computed offline as, 
\begin{align}
\label{eq:lq_system_red_op}
    \widehat{\A} = \Psi_r^\top \A \Phi_r \in \R^{r\times r}, \quad \widehat{\Q} = \Psi_r^\top \Q (\Phi_r \otimes \Phi_r)\in \R^{r\times r^2}.
\end{align}
For general nonlinear operator $f$ that is not in the polynomial form, its evaluation still requires operations that scale with the full dimension $d$. Hyper-reduction techniques such as the discrete empirical interpolation method (DEIM) \cite{chaturantabut2010nonlinear, barrault2004empirical} can be used to bypass this computational bottleneck.

\subsection{Adaptive LIS Basis Construction}
\label{sec:global_lis_basis}
Our LIS bases $\Phi_r$ and $\Psi_r$ are given in terms of generalized eigenvalues of the global Hessian $\bH$, which we define in~\eqref{eq:global_hess} as the expectation of the local Hessian with respect to the posterior.
Because the goal of both dimension reduction and model reduction approaches is to accelerate sampling from the posterior when the posterior is unavailable, this expectation cannot be directly evaluated. Instead, the work~\cite{cui2014likelihood} proposes an adaptive procedure for constructing the LIS bases as posterior samples are generated during MCMC.
After initializing the LIS, the adaptive procedure alternates between running MCMC in the current LIS to add a new (approximate) posterior sample, and updating the LIS from the enriched sample set.
In~\cite{cui2014likelihood}, the MCMC steps used to generate posterior samples within the adaptive LIS construction require evaluation of the full forward operator.
We propose a variant of this adaptive LIS construction strategy that takes advantage of our reduced model to further reduce costs.

\begin{algorithm}[t]
\caption{ROM-accelerated adaptive LIS construction, adapted from \cite{cui2014likelihood}}
\label{alg:adaptive_lis}
\begin{algorithmic}[1]
\Require Posterior mode $\x_\text{map}$; thresholds $\tau_\text{loc}$, $\tau_g$; subchain length $N_\text{sub}$; subspace-distance tolerance $\delta$; maximum number of adaptation steps $k_\text{max}$
\Ensure LIS bases $\Phi$, $\Psi$
\State Solve \hyperref[prob:local-lis]{\textbf{Problem~1}} at $\x_\text{map}$ and store the eigenpairs with $\lambda_i^{\mathrm{loc}}(\x_\text{map}) \geq \tau_\text{loc}$
\State $\Xi^{(1)} \gets$ the stored eigenvectors; \quad $\Phi^{(1)} \gets L_\text{pr}\Xi^{(1)}$, \quad $\Psi^{(1)} \gets L_\text{pr}^{-\top}\Xi^{(1)}$
\State $\mathcal{X}^{(1)} \gets \{\x_\text{map}\}$; \quad $\theta_0^{(1)} \gets \Psi^{(1)\top}\x_\text{map}$
\For{$k = 1, 2, \dots, k_\text{max}$}
    \State Construct the inference-oriented ROM (IO-ROM) with trial basis $\Phi^{(k)}$ and test basis $\Psi^{(k)}$
    \State Run $N_\text{sub}$ HMC steps from $\theta_0^{(k)}$ targeting
    \Statex \hspace{\algorithmicindent} $\widehat{\pi}_\text{post}^{(k)}(\theta \mid \y) \propto \pi_\text{pr}(\theta)\exp\big(-\widehat{\eta}_r^{(k)}(\theta;\y)\big)$
    \Comment{Acceleration with IO-ROM using \cref{eq:io_rom_misfit}}
    \State $\x^{(k+1)} \gets \Phi^{(k)}\theta_{N_\text{sub}}^{(k)}$; \quad $\mathcal{X}^{(k+1)} \gets \mathcal{X}^{(k)} \cup \{\x^{(k+1)}\}$
    \State Evaluate $H(\x^{(k+1)})$ with the FOM, solve \hyperref[prob:local-lis]{\textbf{Problem~1}}, and store the truncated eigenpairs
    \State Solve \hyperref[prob:global-lis]{\textbf{Problem~2}} with the stored eigenpairs of $\mathcal{X}^{(k+1)}$ and threshold $\tau_g$ to obtain $\Xi^{(k+1)}$
    \State $\Phi^{(k+1)} \gets L_\text{pr}\Xi^{(k+1)}$, \quad $\Psi^{(k+1)} \gets L_\text{pr}^{-\top}\Xi^{(k+1)}$
    \If{$\mathcal{D}\big(\Xi^{(k)}, \Xi^{(k+1)}\big) < \delta$}
    \Comment{$\mathcal{D}$ defined in \cref{eq:subspace_dist}}
        \State \textbf{break}
    \EndIf
    \State $\theta_0^{(k+1)} \gets \Psi^{(k+1)\top}\x^{(k+1)}$
\EndFor
\State \Return $\Phi^{(k+1)}$, $\Psi^{(k+1)}$
\end{algorithmic}
\end{algorithm}

\Cref{alg:adaptive_lis} summarizes the IO-ROM-accelerated adaptive procedure.
Two types of eigenvalue problems are solved within the algorithm, one local and one global. Throughout, we let $L_\text{pr} L_\text{pr}^\top = \Gamma_\text{pr}$ denote a square-root factorization of the prior covariance, e.g., the Cholesky factorization.
\begin{enumerate}[(i)]
  \item \label{prob:local-lis} \textbf{Problem 1 (Local LIS).} Given the local Hessian of the data misfit function $H(\x)$ at a given $\x$, find the eigendecomposition of the prior-preconditioned Hessian as,
    \begin{equation}\label{eq:local-lis}
        L_\text{pr}^\top H(\x) L_\text{pr} \, \xi_i^{\mathrm{loc}}(\x) = \lambda_i^{\mathrm{loc}}(\x)\, \xi_i^{\mathrm{loc}}(\x).
    \end{equation}
    Let $\phi_i^{\mathrm{loc}}(\x) = L_\text{pr} \xi_i^{\mathrm{loc}}(\x)$  be the transformed eigenvector that solves the generalized eigenvalue problem for the matrix pencil $(H(\x), \Gamma_\text{pr}^{-1})$. Given a truncation threshold $\tau_{\mathrm{loc}} > 0$, the local LIS is spanned by $\Phi_l^{\mathrm{loc}}(\x) = [\phi_1^{\mathrm{loc}}(\x), \dots, \phi_l^{\mathrm{loc}}(\x)]$ which correspond to the $l$ leading eigenvalues satisfying $\lambda_1^{\mathrm{loc}}(\x) \geq \lambda_2^{\mathrm{loc}}(\x) \geq \dots \geq \lambda_l^{\mathrm{loc}}(\x) \geq \tau_{\mathrm{loc}}$.

    \item \label{prob:global-lis}\textbf{Problem 2 (Global LIS).} Given the (approximate) posterior sample set $\mathcal{X} = \{\x^{(m)}\}_{m=1}^{M}$, each local prior-preconditioned Hessian evaluated at $\x^{(m)}$ is approximated by the truncated low-rank eigendecomposition obtained from \textbf{Problem 1},
    \begin{equation}\label{eq:local-lowrank}
        L_\text{pr}^\top H(\x^{(m)}) L_\text{pr} \approx \sum_{i=1}^{l(m)} \lambda_i^{\mathrm{loc}}(\x^{(m)})\, \xi_i^{\mathrm{loc}}(\x^{(m)})\, \xi_i^{\mathrm{loc}}(\x^{(m)})^\top,
    \end{equation}
    where $\lambda_i^{\mathrm{loc}}(\x^{(m)}) \geq \tau_{\mathrm{loc}}$ for all $m = 1, \dots, M$ and $i = 1, \dots, l(m)$. We replace each local preconditioned Hessian with this rank-$l(m)$ approximation in \cref{eq:local-lowrank} to approximate the global preconditioned Hessian, whose eigendecomposition is given as
     \begin{equation}\label{eq:global-lis}
        \left( \frac{1}{M} \sum_{m=1}^{M} \sum_{i=1}^{l(m)} \lambda_i^{\mathrm{loc}}(\x^{(m)})\, \xi_i^{\mathrm{loc}}(\x^{(m)})\, \xi_i^{\mathrm{loc}}(\x^{(m)})^\top \right) \xi_j = \lambda_j \xi_j .
    \end{equation}  
    Let $\Xi_r = [\xi_1, \dots, \xi_r]$ correspond to the $r$ leading eigenvalues of \cref{eq:global-lis}, $\lambda_1 \geq \dots \geq \lambda_r \geq \tau_g$, where $\tau_g$ is the global truncation threshold. The non-orthogonal basis $\Phi_r = L_\text{pr} \Xi_r$ approximates the generalized eigenvectors for the matrix pencil $(\mathbf{H}, \Gamma_\text{pr}^{-1})$ in \cref{eq:gev}, and thus spans a global LIS. 
\end{enumerate}

In practice, only the truncated eigenpairs from \textbf{Problem 1} are stored, requiring a $d \times l(m)$ block per sample instead of a $d \times d$ matrix, and \cref{eq:global-lis} is solved through a thin SVD of the $d \times \sum_m l(m)$ matrix that collects the scaled local eigenvectors $(\lambda_i^{\mathrm{loc}}/M)^{1/2}\, \xi_i^{\mathrm{loc}}$, so no $d \times d$ matrix is formed or stored. This procedure is thus scalable to high-dimensional problems with large $d$. 
    
Each LIS update step only requires one full-order local Hessian evaluation (line 8), since the truncated eigenpairs of earlier samples are stored and reused, while all $N_\text{sub}$ likelihood evaluations in the subchain use the IO-ROM (line 6). The number of subchain iterations $N_\text{sub}$ is chosen so that the final state is approximately decorrelated from the initial state. The adaptive procedure stops after $k_\text{max}$ steps or when the weighted subspace distance
\begin{align}
\label{eq:subspace_dist}
    \mathcal{D}\big(\Xi^{(k)}, \Xi^{(k+1)}\big) =
    \sqrt{1 - \big\|\big(\Xi^{(k)} D^{(k)}\big)^\top \big(\Xi^{(k+1)} D^{(k+1)}\big)\big\|_F^2}
\end{align}
falls below $\delta$, where $D^{(k)} = \operatorname{diag}\big((\hat{\lambda}_i^{(k)})^{1/4}\big)$ with normalized eigenvalues $\hat{\lambda}_i^{(k)} = \lambda_i^{(k)} / \sum_j \lambda_j^{(k)}$. This distance weights changes in the dominant LIS directions more heavily than changes in the less informed ones.

\subsection{Related Model Reduction Methods}
\label{sec:method_mor_compare}
Our proposed IO-ROM builds on the work~\cite{qian2022model} that established links between system-theoretic balanced truncation and inference-oriented model reduction for \textit{linear} Bayesian smoothing problems. 
In the linear-Gaussian setting, the work~\cite{qian2022model} links the global Hessian and the prior covariance to system-theoretic observability and reachability Gramians, enabling the resulting reduced model to inherit stability and error guarantees from balanced truncation.
Our approach for the nonlinear Bayesian smoothing problem proposes Petrov-Galerkin projection directly onto the LIS basis defined by the global Hessian and prior covariance. Because the links to system-theoretic Gramians break down in the nonlinear setting, we do not inherit stability or error guarantees from systems theory, but we provide numerical results in the next section demonstrating the empirical success of the method.

Another family of closely related approaches based on the proper orthogonal decomposition (POD) is presented in~\cite{cui2016scalable}.
A POD basis is defined in terms of a state \textit{snapshot} matrix consisting of state data, e.g., from different time instances, initial conditions, or parameters.
The POD basis is then given by the leading left singular vectors of the snapshot matrix: this has the Eckart-Young property of defining the \textit{optimal} basis for reconstructing the snapshot data.
POD-Galerkin reduced models are then obtained via Galerkin projection (where the test basis and the trial basis are the same) onto the POD basis. 
In~\cite{cui2016scalable}, the authors combine LIS dimension reduction with POD-Galerkin reduced models for a parameter inference problem.
They show that POD based on generating state snapshots from the posterior restricted to the LIS empirically outperforms POD based on the prior.
In our study, we label the two posterior approximation methods with the LIS- and prior-based POD  as \method{LIS-POD} and \method{prior-POD} respectively. 

We note that in the setting of~\cite{cui2016scalable}, the parameter and the state are distinct quantities, so state snapshot data are generated by first drawing parameter snapshots from either the prior or the posterior and then mapping these parameters to state snapshots by solving the PDE.
In our setting, the equivalent approach would be to draw initial conditions from the prior or the posterior and then generate state snapshots by evolving the dynamics~\eqref{eq:dynamics}.
Let $\mathbf{S}_{\rm prior}$ and $\mathbf{S}_{\rm LIS}$ respectively denote the matrices of state snapshots with the initial state drawn from the prior distribution $\pi_\text{pr}(\x)$ and the posterior restricted on LIS i.e., the pushforward distribution of  $\widetilde{\pi}_\text{post}(\x_r \mid \y)$ in \cref{eq:reduced_posterior} through the linear transformation $\x_r \mapsto \Phi_r \x_r$. 
For both methods, we take the $r$ leading left singular vectors of the corresponding snapshot matrix as the POD basis, stored as the columns of $\mathbf{V}_r^{\text{prior-POD}}$ and $\mathbf{V}_r^{\text{LIS-POD}}$. The POD reduced models are then obtained by Galerkin projection (where the test basis and the trial basis are the same) onto this POD basis. 
\Cref{tab:rom_variants} summarizes connections and differences between these three approaches.

\begin{table}[htbp]
  \centering
  \begin{tabular}{lccc}
    \toprule
    Method & Projection & Trial / test basis & Basis criterion \\
    \midrule
    \method{IO-ROM}    & Petrov--Galerkin & $\Phi_r$ / $\Psi_r$ & \makecell{inference structure} \\
    \method{prior-POD} & Galerkin & $\mathbf{V}_r^{\method{prior-POD}}$ & \makecell{state reconstruction} \\
    \method{LIS-POD}   & Galerkin & $\mathbf{V}_r^{\method{LIS-POD}}$ & \makecell{state reconstruction} \\
    \bottomrule
  \end{tabular}
  \caption{Inference-oriented ROM and the POD-based baselines. The \method{IO-ROM} bases are determined by the low-dimensional structure of the inference problem, whereas the POD bases minimize the state reconstruction error over snapshot trajectories.}
  \label{tab:rom_variants}
\end{table}

In \Cref{sec:numerics}, we will show numerically that these state-of-the-art POD approaches yield less accurate posterior approximations than our proposed inference-oriented approach.
This is because the POD bases are built to reconstruct state trajectories in the snapshot matrix rather than to capture the low-dimensional structure of the inference problem. 
In \method{prior-POD}, the basis $\mathbf{V}_r^{\text{prior-POD}}$ are constructed to preserve the prior variability and are blind to the data. 
In \method{LIS-POD}, although the snapshot trajectory initial conditions lie in the LIS, simulating~\eqref{eq:dynamics} will generally lead subsequent states to leave the LIS, so that the snapshot matrix does not lie completely within the LIS. The resulting $\mathbf{V}_r^{\text{LIS-POD}}$ therefore de-aligns with the LIS, leading to a less accurate posterior approximation.

\section{Viscous Burgers' Equation Smoothing Problem}
\label{sec:numerics}
In this section, we describe the experiment setup in \Cref{sec:exp_setup}, present the results for ROM-accelerated LIS construction procedure in \Cref{sec:numerics_global_lis}, and show posterior approximation  results for different model reduction methods in \Cref{sec:num_posterior}.

\subsection{Experiment Setup}
\label{sec:exp_setup}
We demonstrate the proposed inference-oriented model reduction approach on a nonlinear smoothing (i.e., initial condition estimation) problem governed by the viscous Burgers' equation, a nonlinear analogue of the heat equation experiment in \cite{qian2022model} with an additional nonlinear advection term. The viscous Burgers' equation is a canonical testbed for nonlinear model reduction \cite{peherstorfer2016data, lee2020model} and data assimilation \cite{gejadze2013analysis, chen2023reduced}, with broad applications in fluid dynamics, nonlinear acoustics, and traffic flow modeling \cite{burgerseq}. 
We consider the spatial domain  $\Z=[0,1]$ and the assimilation window  $\mathcal{T}=[0,0.2]$, with the spatial variable $z\in \Z$ and time variable $t \in \mathcal{T}$.  The continuous velocity field $u: \mathcal{T}\times \Z \rightarrow \R$ is governed by Burgers' equation, 
\begin{align}
\label{eq:burgers_eq}
 \frac{\partial u}{\partial t} + u  \frac{\partial u}{\partial z} = \nu \frac{\partial^2 u}{\partial z^2},
\end{align}
where the left-hand side represents nonlinear advection arising from conservation laws, and the right-hand side models diffusive effects with a scalar $\nu$. We set $\nu=0.02$ in the experiments.  
We impose periodic boundary conditions $u(t,0) = u(t,1)$, so the spatial domain can be identified with $[0,1)$, where the endpoint $z=1$ coincides with $z=0$. We discretize $[0,1)$ with $d = 249$ uniformly spaced grid points
\begin{align}
    z_j = j\,\Delta z, \qquad j = 0, 1, \dots, d-1, \qquad \Delta z = \frac{1}{d},
\end{align}
and collect them in $\z = (z_0, z_1, \dots, z_{d-1})^\top \in \R^{d}$. 
A standard finite-difference discretization scheme on $\z$ yields a linear quadratic dynamical system for the semi-discrete state $\vu : \mathcal{T} \to \R^d$, 
\begin{equation}
\left\{
\begin{aligned}
\frac{\mathrm{d}\vu}{\mathrm{d}t} &= \A\vu + \Q\,(\vu \otimes \vu), \\
\vu(0) &= \x,
\end{aligned}
\right.
\end{equation}
where $\x \in \R^d$ denotes the initial velocity field after the spatial discretization, and $\A \in \R^{d \times d}$ and $\Q \in \R^{d \times d^2}$ are the linear and quadratic operators arising from the discretization of the diffusion and advection terms, respectively. As mentioned earlier, the reduced operators $\widehat{\A}$ and $\widehat{\Q}$ of this linear quadratic system can be precomputed 
offline with \cref{eq:lq_system_red_op}.

A  Gaussian random field (GRF) prior is placed on the continuous initial velocity function $x: \Z \rightarrow \R $, where each random realization evaluated at $z \in \Z$ is given by the truncated Karhunen--Lo\`eve (KL) expansion
\begin{align}
\label{eq:prior_kl}
    x(z) = \bar{x}(z) + \sqrt{\gamma_0}\,\zeta_0 + \sum_{k=1}^{K} \sqrt{\gamma_k}\left(\zeta_k^{c}\cos(2\pi k z) + \zeta_k^{s}\sin(2\pi k z)\right)
\end{align}
where $\zeta_0,\, \zeta_k^{c},\, \zeta_k^{s}\iid \mathcal{N}(0,1) $,  and the prior mean $\bar{x}(z) = \sin(2\pi z)$.  The constants $\{\gamma_k\}_{k=0}^K$ are the  Mat\'ern-type eigenvalues given as
\begin{equation}\label{eq:prior_eigs}
    \gamma_k = \sigma^2 \left(1 + (2\pi \ell k)^2\right)^{-\beta}, \qquad k = 0, 1, \dots, K.
\end{equation}
with the prior noise scale $\sigma^2$,  the correlation length $\ell$, and the spectral decay rate $\beta$. The resulting prior on $x$  is Gaussian process with the mean function  $\bar{x}(z)$ and the covariance function $c(z,z') = \gamma_0 + \sum_{k=1}^K \gamma_k \cos\big(2\pi k (z - z')\big)$.
On the uniform mesh $\z$, the discrete initial state has the Gaussian-distributed prior $\x \sim \N(\mu_\text{pr}, \Gamma_\text{pr})$. The mean vector $\vmu_{\mathrm{pr}} \in \R^d$ has entries $\mu_{\mathrm{pr}}^i = \bar{x}(z_i)$. The covariance matrix $\Gamma_\text{pr} \in  \R^{d\times d}$ is specified with the covariance function as $\Gamma^{i,j}_\text{pr}=c(z_i,z_j)$, where $K = (d-1)/2=124$ to give a full rank $\Gamma_\text{pr}$.
Noisy partial observations of the velocity field are collected at discrete times over $[0,0.2]$  with an interval of $\Delta t = 10^{-3}$ and $n_t = 201$.  At each time, we observe the state at a single spatial location $z_{\mathrm{obs}} \approx 2/3$ through the linear observation operator $\C = \mathbf{e}_{j}^\top \in \R^{1 \times d}$, where $\mathbf{e}_{j}$ is the $j$-th canonical basis vector and $z_{j}$ is the grid point nearest $2/3$. A measurement at time $t_i$ is generated as
\begin{equation}\label{eq:obs_model}
    \y_i = \C \vu_i + \epsilon_i, \qquad \epsilon_i \overset{\text{i.i.d.}}{\sim} \mathcal{N}(0, \sigma_\epsilon^2),
\end{equation}
where $\vu_i$ denotes the semi-discrete state at time $t_i$ and the noise standard deviation is $\sigma_\epsilon = 0.05$.

\begin{figure}[htp]
    \centering   
    \includegraphics[width=\linewidth]{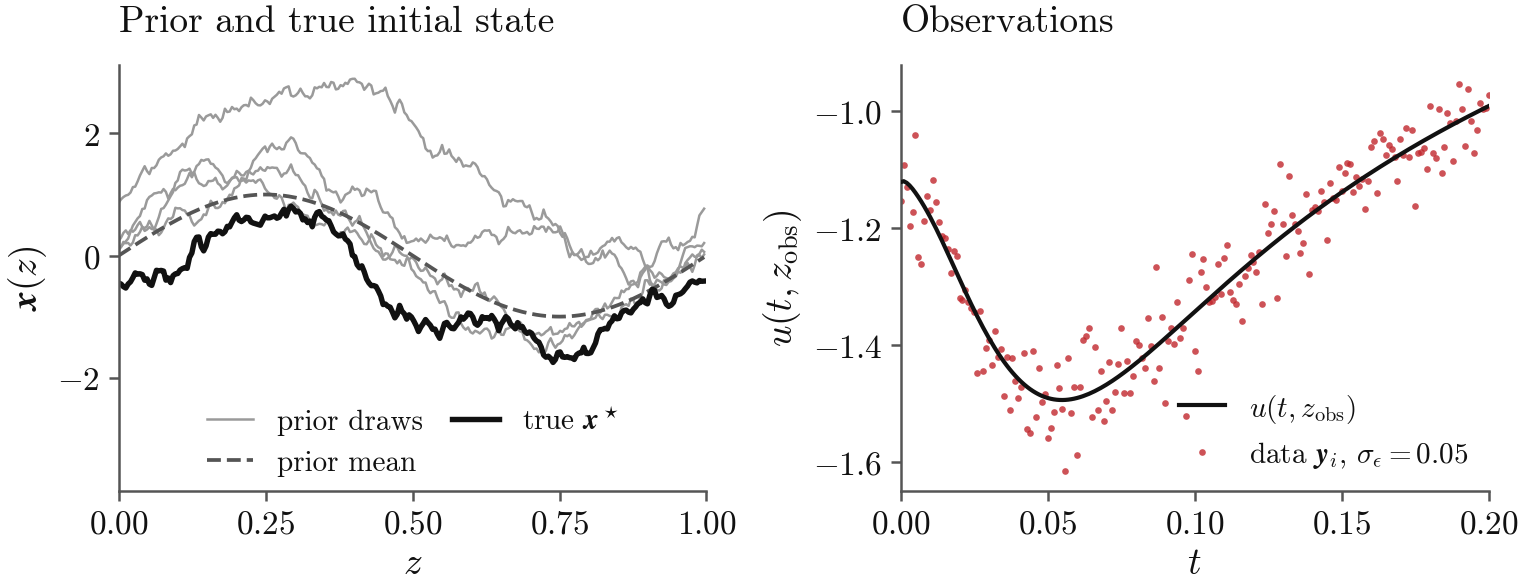}
    \caption{Bayesian inverse problem setup.
    \textbf{Left:} prior mean (dashed), random prior realizations (gray), and the ground-truth initial state $\x^\star$ (black) as a draw from the prior.
    \textbf{Right:} the solution $u(t, z_{\mathrm{obs}})$  generated by $\x^\star$ over the assimilation window (black line), and the noisy observations $\boldsymbol{y}_i$ with noise level $\sigma_\epsilon = 0.05$ (red dots).}
    \label{fig:problem_setup_prior_data}
\end{figure}

\begin{figure}[htp]
    \centering
    \includegraphics[width=\linewidth]{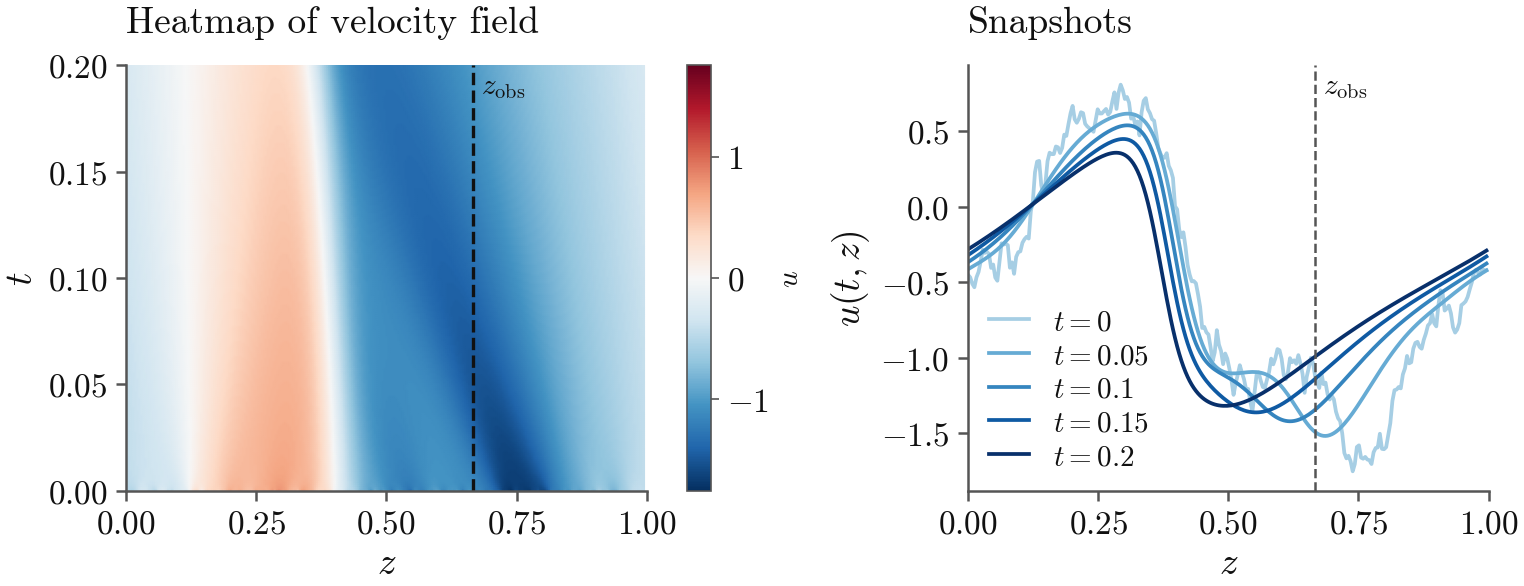}
    \caption{Forward dynamics of the viscous Burgers' equation from the initial state $\x^\star$ over the assimilation window.
\textbf{Left:} space--time evolution of the velocity field $\vu(t)$. \textbf{Right:} velocity snapshots at $t \in \{0, 0.05, 0.1, 0.15, 0.2\}$.}
    \label{fig:problem_setup_forward_dynamics}
\end{figure}

\Cref{fig:problem_setup_prior_data} shows the Bayesian inverse problem setup. The left panel visualizes the prior on $\z$ with a few random realizations (gray lines), where we set $\ell = 0.5$, $\sigma = 0.8$, $\beta = 1$. The ground-truth initial state $\x^\star$ is a realization from this prior (black line). The right panel shows the observational data collected over the assimilation window (red dots).
\Cref{fig:problem_setup_forward_dynamics} shows the  dynamics of the nonlinear system governed by Burgers' equation. The left panel visualizes the velocity field $\vu(t)$ over the assimilation window, where the nonlinear advection is evident: the strongly negative region (blue) drifts left while the front near $z \approx 0.4$ remains sharp. The right panel shows some velocity snapshots over the assimilation window, where the diffusion is evident: the high-frequency initial profile is rapidly smoothed and the overall amplitude decays over time. 

This Burgers' smoothing problem is a proof-of-concept for nonlinear Bayesian smoothing with low-dimensional inference structure. The high-frequency structure of the true initial state $\x^\star$ is damped by diffusion before they can influence the observations (\Cref{fig:problem_setup_forward_dynamics}, right), and the observations come from a single location $z_{\mathrm{obs}}$ (\Cref{fig:problem_setup_prior_data}, right). As a result, the information the observations carry about $\x^\star$ is concentrated in a few directions, which is the low-dimensional structure LIS exploits. 

\subsection{Accelerated Global LIS Basis Construction}
\label{sec:numerics_global_lis}
We demonstrate the performance of the ROM-accelerated adaptive procedure for global LIS basis construction on the Burgers' smoothing problem, where we compare both the alignment of the resulting bases and computing time to the adaptive procedure from \cite{cui2014likelihood} without model reduction. These two procedures differ only in the forward model used within the subspace MCMC: the FOM-based procedure simulates the full-order system, whereas the ROM-accelerated procedure uses the IO-ROM with trial basis $\Phi_r$ and test basis $\Psi_r$, rebuilt at every outer iteration as the basis is updated.
The iterations that update the basis in \cref{alg:adaptive_lis}  are referred as \emph{outer iterations}, to distinguish them from the iterations within MCMC chains. For both procedures, we use the same numerical configuration: basis truncation thresholds $\tau_\text{g} = \tau_\text{loc} = 10^{-3}$ and stopping tolerance $\delta = 2.5\times10^{-5}$ for the outer iterations. 
In each outer iteration, a single chain No-U-Turn Sampler (NUTS) \cite{hoffman2014no}, an adaptive HMC variant, is ran on the current subspace for 25 warm-up steps and $N_\text{sub} = 50$ post-warm-up draws. Only the final draw is retained as the next point at which the Hessian is evaluated in \cref{alg:adaptive_lis}. Each chain is also warm-started from the final draw of the previous outer iteration, mapped into the coordinates of the updated basis. 

\begin{figure}[htp]
    \centering
    \includegraphics[width=\linewidth]{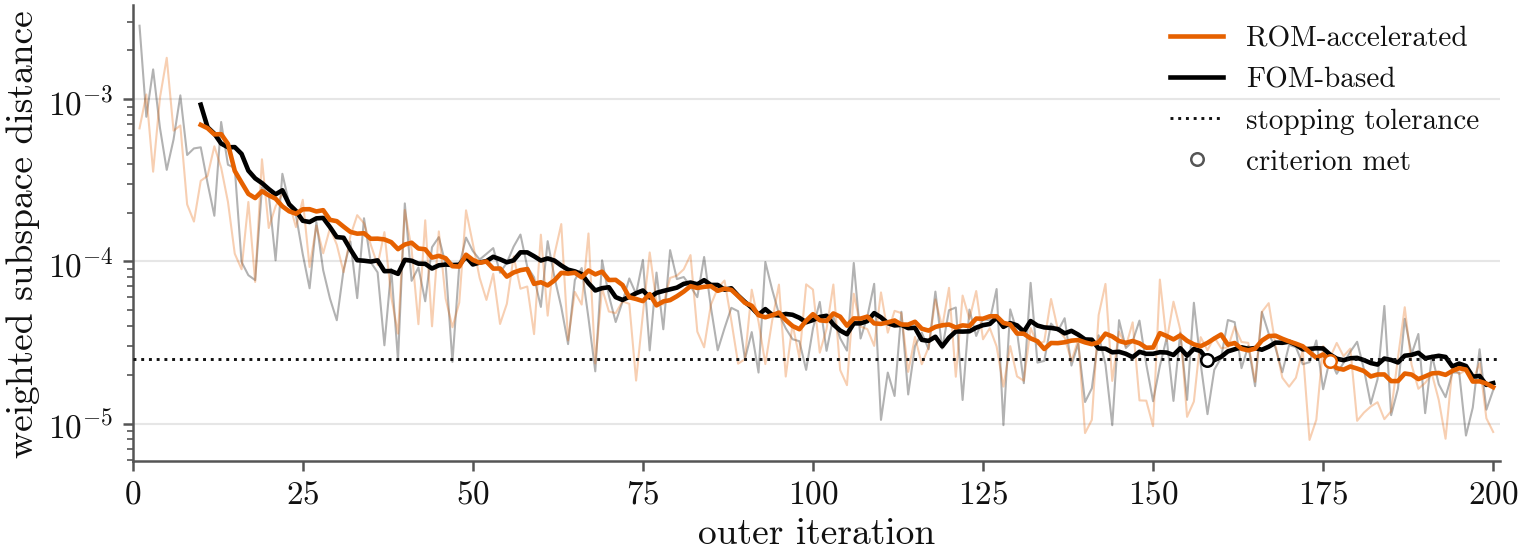}
     \caption{Adaptive global LIS basis construction. Weighted subspace distance between successive LIS estimates from \cref{eq:subspace_dist} for the ROM-accelerated and FOM-based procedures.
Faint lines show per-iteration values; bold lines show the
10-iteration moving average. The dotted line marks the stopping
tolerance $\delta = 2.5\times10^{-5}$, and circles mark the iteration at which each procedure meets the stopping criterion.}
    \label{fig:lis_convergence}
\end{figure}

\Cref{fig:lis_convergence} shows the convergence of the ROM-accelerated procedure (orange) and the FOM-based procedure (black). The subspace distance between consecutive iterates decreases by roughly two orders of magnitude, and the trajectories of the two procedures closely match.
Because finite-sample estimation introduces non-negligible noise into the per-iteration subspace distances, we base the stopping criterion on the average of the last 10 distances: each procedure terminates once this average drops below $\delta$. We further run both procedures up to $200$ iterations to check their agreement even after the stopping criterion is met. 
When the stopping criterion is met (marked with circles), the weighted subspace distance between the final subspaces produced by the ROM-accelerated and FOM-based procedures is $2.2\times10^{-4}$, which is below the finite-sample noise floor of $5.2\times10^{-4}$ estimated from two independent runs of the FOM-based procedure. 
In terms of computing time, the ROM-accelerated procedure is $1.9\times$ faster than the FOM-based procedure per iteration, even though the FOM simulation exploits sparse matrix operations. We expect that computational speedups using the ROM-accelerated procedure would be even greater on larger-scale problems.

\subsection{Model and Dimension Reduction for Posterior Approximation}\label{sec:num_posterior}
This section presents numerical results on a model Bayesian smoothing problem based on Burgers' equation. \Cref{sssec: num setup} describes the problem setup and error metrics, and \Cref{sssec: num results} presents posterior approximation results. 

\subsubsection{Setup and Error Metrics}\label{sssec: num setup}
All methods are combined with NUTS to sample from the related (approximate) posterior distributions. For NUTS, we set the target acceptance rate to $0.9$ and the maximum tree depth to $7$, and run 4 chains, each with 500 warm-up iterations and 12{,}000 post-warm-up samples. In total, $N = 48{,}000$ posterior samples are obtained for all methods to estimate their posterior quantities of interest. 
We also precondition NUTS chains by setting the mass matrix to the Laplace approximation of the posterior precision matrix; for subspace NUTS, this matrix is projected onto the related subspace. This preconditioning step is a standard practice to improve MCMC efficiency in solving high-dimensional PDE inverse problems \cite{martin2012stochastic, bui2014solving}. The convergences of NUTS chains have been checked with $\hat{R} < 1.01$ and a bulk ESS of at least $400$ for all components. 

To evaluate the approximation accuracy, we use the samples drawn from the full posterior in~\eqref{eq:posterior} as the reference, labeled \method{Full-FOM}. 
We will also compare our proposed method to the approximate posterior~\eqref{eq:reduced_posterior} obtained with the dimension-reduction-only approach of~\cite{cui2014likelihood}, which samples within the LIS using the full model. We label this method \method{LIS-FOM}. 
The two existing POD-based model reduction methods described in \Cref{sec:method_mor_compare}, \method{prior-POD} and \method{LIS-POD}, are included as model reduction baselines. 
The reduction basis in \method{prior-POD} is built without posterior sampling because the initial states are directly drawn from the Gaussian prior distribution $\N(\mu_\text{pr}, \Gamma_\text{pr})$. 
By design, \method{LIS-POD} requires samples from the reduced posterior in \cref{eq:reduced_posterior}, which in turn are expensive to generate without a ROM. To bypass this challenge, \cite{cui2016scalable} propose a heuristic procedure that adaptively builds the LIS and POD bases at the same time.
In our experiment, we assume the LIS basis $\Phi_r$ and the reduced posterior are available before building the POD basis, to focus on the comparison between the POD basis and the inference-oriented bases. This setting is favorable to \method{LIS-POD}, since the cost of obtaining the reduced posterior samples is not included.
For both \method{prior-POD} and \method{LIS-POD}, we draw $K_\text{snap}=20$ realizations of the initial state to construct their snapshot matrices $\mathbf{S}_\text{LIS}$ and  $\mathbf{S}_\text{prior}$ as described in \cref{sec:method_mor_compare}.

Approximation accuracy of each method is evaluated at two levels based on error measures estimated with posterior samples: (a) the first two posterior moments: mean and covariance used in the linear inverse problem paper \cite{spantini2015optimal, qian2022model} and (b) the full posterior density used in \cite{cui2016scalable}, which additionally captures non-Gaussian features of the approximate distributions. 
We let $\pi_\method{ref}$, $\mu_\method{ref}$, and $\Gamma_\method{ref}$ respectively denote the density, mean, and covariance of the reference posterior distribution \method{Full-FOM}. Let $\pi_\method{approx}$, $\mu_\method{approx}$, and $\Gamma_\method{approx}$ respectively denote the posterior density, mean, covariance matrix of an approximation, from \method{LIS-FOM} and the ROM-based methods in \Cref{tab:rom_variants}. 
The error measures are given as, 
\begin{enumerate}[(a)]
  \item \textbf{Posterior moments.} For the posterior mean, we use the relative squared Mahalanobis distance induced by $\Gamma_\method{ref}^{-1}$,
  \begin{align}
  \label{eq:mean_error}
    \frac{\|\mu_\method{approx} - \mu_\method{ref}\|_{\Gamma_\method{ref}^{-1}}^2}{\|\mu_\method{ref}\|_{\Gamma_\method{ref}^{-1}}^2}
    = \frac{(\mu_\method{approx} - \mu_\method{ref})^\top \Gamma_\method{ref}^{-1}(\mu_\method{approx} - \mu_\method{ref})}{\mu_\method{ref}^\top \Gamma_\method{ref}^{-1}\mu_\method{ref}},
  \end{align}
  and for the posterior covariance, the squared F\"orstner distance
  \begin{align}
  \label{covariance_error}
    d_{\mathcal F}^2(\Gamma_\method{approx}, \Gamma_\method{ref})
    = \sum_{i=1}^d \ln^2 \lambda_i,
  \end{align}
  where $\{\lambda_i\}_{i=1}^d$ are the generalized eigenvalues of the pencil $(\Gamma_\method{approx}, \Gamma_\method{ref})$, i.e., $\Gamma_\method{approx} v_i = \lambda_i \Gamma_\method{ref} v_i$, and $d$ is the parameter dimension. Both measures are estimated by plugging in the sample means and sample covariances of the corresponding posterior sample sets. For the methods that sample in the subspace, these estimates are Rao--Blackwellized following \cite{cui2014likelihood}: the components on the complementary subspace is computed analytically from the prior rather than sampled.

  \item \textbf{Posterior distribution.} The squared Hellinger distance is given as
  \begin{align}
  \label{eq:dist_error}
    d_H^2(\pi_\method{approx}, \pi_\method{ref})
    = \frac12 \int \Big(\sqrt{\pi_\method{approx}(\x)} - \sqrt{\pi_\method{ref}(\x)}\Big)^2 \,\mathrm{d}\x,
  \end{align}
  which is an $f$-divergence with $f(t) = \tfrac12(\sqrt{t}-1)^2$, i.e.,
  \begin{align}
    \label{eq:dist_error_ratio}
    d_H^2(\pi_\method{approx}, \pi_\method{ref})
    = \mathbb{E}_{\pi_\method{ref}}\left[\frac12\left(\sqrt{\frac{\pi_\method{approx}(\x)}{\pi_\method{ref}(\x)}} - 1\right)^2\right]
    = 1 - \mathbb{E}_{\pi_\method{ref}}\left[\sqrt{\frac{\pi_\method{approx}(\x)}{\pi_\method{ref}(\x)}}\,\right].
  \end{align}
  Instead of  plugging in the kernel density estimates for $\pi_\method{approx}$ and $\pi_\method{ref}$ in \cref{eq:dist_error}, we estimate the expectation in \cref{eq:dist_error_ratio} only using samples from $\pi_\method{ref}$ and pointwise evaluations of the likelihood ratio, yielding a more efficient estimator. 
\end{enumerate}

\subsubsection{Results and Discussion}\label{sssec: num results}
\begin{figure}[htp]
    \centering
    \includegraphics[width=\linewidth]{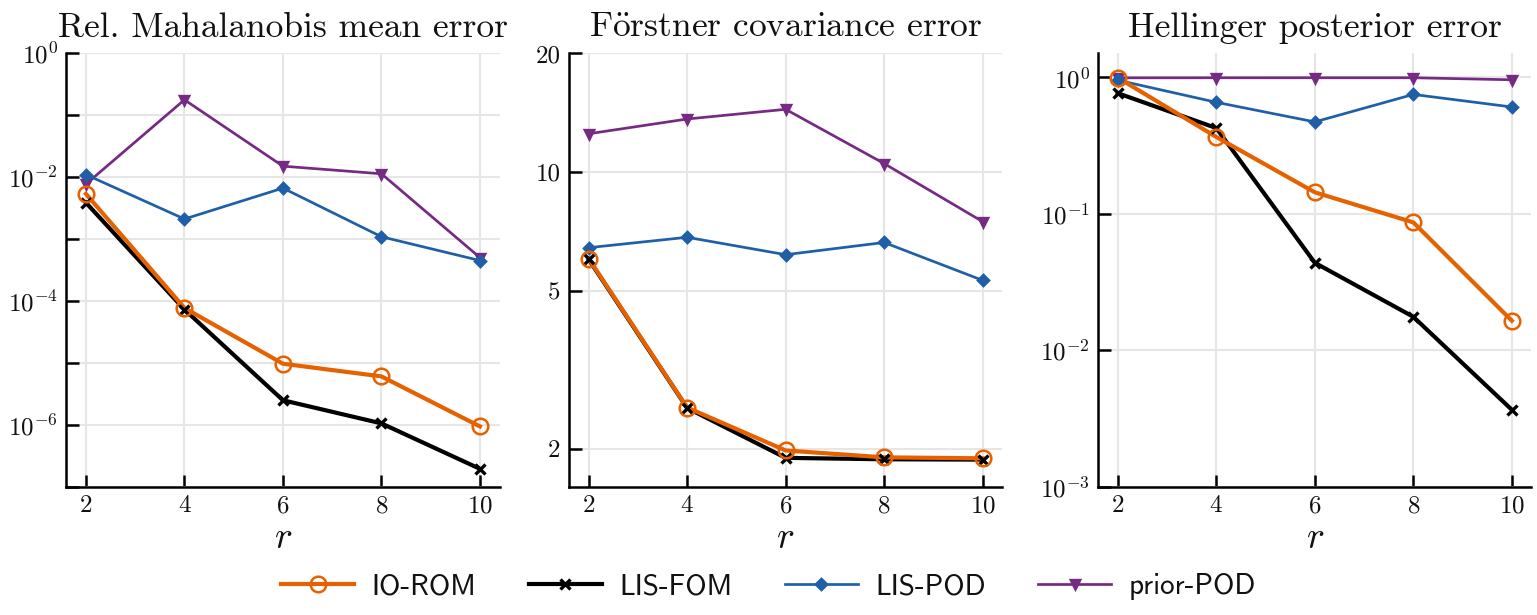}
\caption{Accuracy of the approximate posteriors relative to the \method{Full-FOM} reference.
\textbf{Left}: relative Mahalanobis error of the posterior mean in \cref{eq:mean_error}. \textbf{Middle}: F\"orstner distance between posterior covariances in \cref{covariance_error}. \textbf{Right}: squared Hellinger distance between posteriors \cref{eq:dist_error}. Method labels are defined in \cref{tab:rom_variants}. The proposed method \method{IO-ROM} closely tracks \method{LIS-FOM} in all the three measures compared to other two POD baselines.}    
\label{fig:accuracy}
\end{figure}

\Cref{fig:accuracy} reports the accuracy results for the four approximation methods, where the estimated errors for each method are plotted against the approximation basis rank $r$. 
We find the proposed \method{IO-ROM} method (orange) yields more accurate posterior approximations than both POD baselines, \method{LIS-POD}~(blue) and \method{prior-POD}~(purple). 
The accuracy gap between \method{LIS-POD} and \method{IO-ROM} can be explained by the difference in their inference subspaces. As discussed in \cref{sec:method_mor_compare}, \method{IO-ROM} performs the prior-to-posterior update on LIS and \method{LIS-POD} misses some directions on LIS. As a result, \method{LIS-POD} fails to update all directions in the $r$-dimensional LIS as \method{IO-ROM} dose, leading to less accurate approximation. 
Our proposed method achieves accuracy much closer to that of the dimension-reduction-only \method{LIS-FOM} approach (black). 

\begin{figure}[htp]
    \centering
    \includegraphics[width=\linewidth]{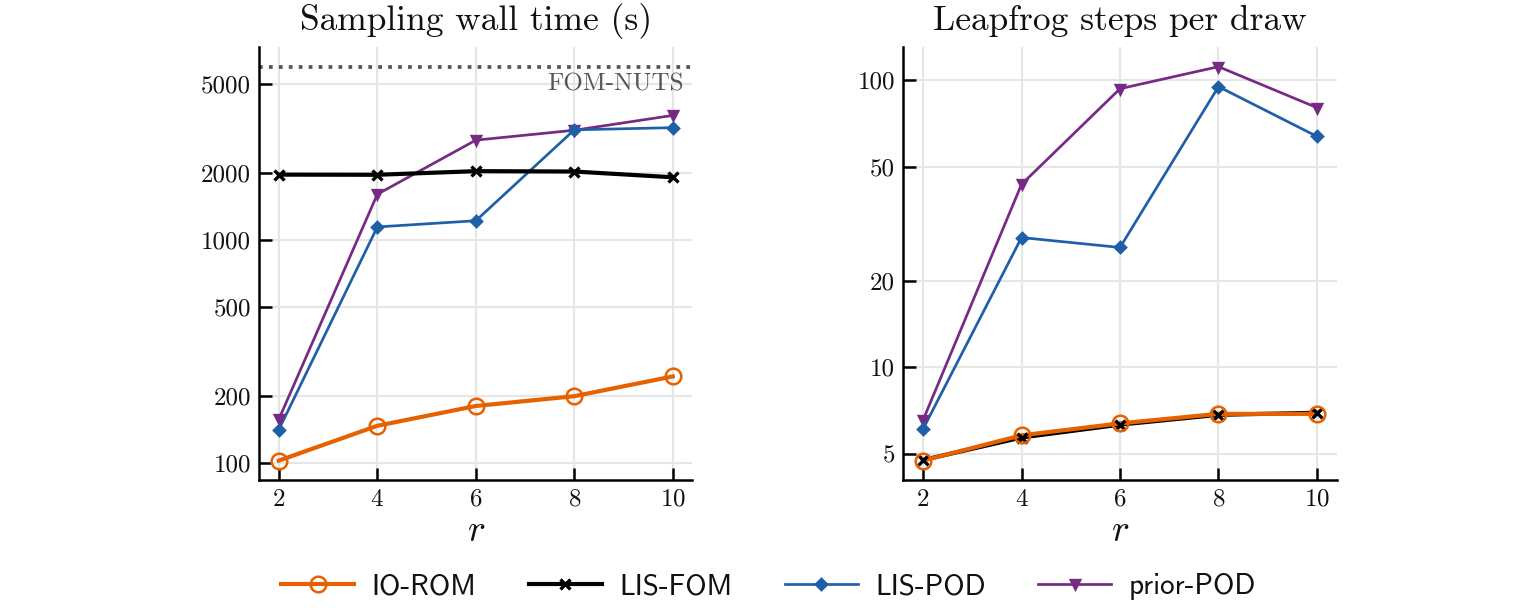}
    \caption{Posterior sampling efficiency for the approximation methods. \textbf{Left}: sampling wall time in seconds; the dotted line marks the cost of \method{Full-FOM}.
    \textbf{Right}: average number of leapfrog steps per NUTS draw.
    \method{IO-ROM} and \method{LIS-FOM} require nearly identical numbers of leapfrog steps while \method{IO-ROM} costs significantly less sampling time. The two POD-based methods require more leapfrog steps per draw than \method{IO-ROM}, which drives their higher sampling wall time.}
    \label{fig:cost}
\end{figure}

Sampling efficiency of each method is assessed by comparing both the sampling wall time and the average number of leapfrog steps per NUTS draw. The two panels of \Cref{fig:cost} show the sampling wall time (in seconds) and the number of leapfrog steps per NUTS draw, respectively, against the reduced dimension $r$. 
The left panel illustrates the computational cost reduction achieved by \method{IO-ROM}, and the right panel explains where this cost reduction comes from: \method{IO-ROM} and \method{LIS-FOM} require nearly the same number of leapfrog steps per draw (about 5 at $r = 2$, rising to about 7 at $r = 10$), so the $8$--$20\times$ speedup of \method{IO-ROM} over \method{LIS-FOM} comes entirely from the cheaper ROM-based likelihood evaluation.
In contrast, the two POD-based baseline methods also use a rank-$r$ ROM for likelihood evaluation, but for $r \geq 4$ they require roughly 25--110 leapfrog steps per draw, about $4$--$16\times$ more than \method{IO-ROM}, resulting in longer sampling wall time.
The number of leapfrog steps per draw reflects the geometry of the target posterior because NUTS builds longer trajectories when the posterior is poorly conditioned or strongly curved. The nearly identical step counts of \method{IO-ROM} and \method{LIS-FOM} indicate that \method{IO-ROM} preserves the geometry of the LIS posterior, whereas the much larger counts of the POD-based methods suggest that their likelihood approximations may distort it. 
Overall, our results show that our proposed inference-oriented ROM approach leads to accurate posterior approximation at much lower cost than LIS dimension reduction alone.

\section{Conclusions}
\label{sec:cls}
We consider the Bayesian inverse problem of inferring the unknown initial state in a nonlinear dynamical system from indirect noisy observations collected over an assimilation window. 
Applying standard MCMC methods to solve this nonlinear problem faces two major computational challenges due to the high state dimension: sampling a high-dimensional posterior (smoothing) distribution and simulating the high-dimensional system at every likelihood evaluation. 
Existing dimension reduction methods for Bayesian inference \cite{cui2014likelihood} exploits the intrinsic low-dimensional inference structure by sampling only within a low-dimensional likelihood-informed subspace (LIS). 
However, these approaches still require simulating the high-dimensional system to obtain samples within the LIS. 
We propose a new inference-oriented model reduction approach that obtains a reduced dynamical system approximation via Petrov-Galerkin onto the LIS. 
The resulting reduced-order model (\method{IO-ROM}) is inference-oriented because it preserves state directions that are most informed by the likelihood (relative to the prior) while discarding the directions that are the least informed by the likelihood.  
The ROM is cheap to evaluate and can be used to accelerate both the adaptive construction of the LIS as well as posterior approximation within the LIS. 

Numerical experiments on a Burgers' equation smoothing problem demonstrate our method (\method{IO-ROM}) achieves comparable approximation accuracy as \method{LIS-FOM} from \cite{cui2014likelihood}, implying the inference-oriented ROM introduces little error beyond LIS dimension reduction itself.
\method{IO-ROM} samples $8$--$20\times$ faster than \method{LIS-FOM}, and this speedup comes entirely from cheaper likelihood evaluations because both methods take nearly the same number of leapfrog steps per draw in HMC sampling.  
The same number of leapfrog steps also suggests \method{IO-ROM} preserves the geometry of the \method{LIS-FOM} posterior even with the reduced dynamics. 
The two POD baselines are less accurate and slower to sample than \method{IO-ROM}, supporting the discussion in \cref{sec:method_mor_compare} that model reduction for posterior approximation should target the inference problem rather than state reconstruction.

Open questions for future work include: theoretical guarantees and error analysis for posterior approximation based on \method{IO-ROM} with nonlinear dynamics and non-Gaussian posteriors, and why restricting inference to the LIS produces more efficient NUTS chains than other subspaces. 
Another natural direction is to combine inference-oriented model reduction with nonlinear filtering algorithms, such as particle filters, which are known to suffer from the curse of dimensionality.

\section*{Acknowledgments}
EQ and WY gratefully acknowledge partial support from the United States Air Force Office of Scientific Research under FA9550-24-1-010 and from the United States Department of Energy Office of Science Advanced Scientific Computing Research under DE-SC0024721. 

\bibliographystyle{plain}
\bibliography{references}

\end{document}